\documentclass[12pt, a4article]{amsart}   	% use "amsart" instead of "article" for AMSLaTeX format
\usepackage[top=1.15in, bottom=1.15in, left=1.17in, right=1.17in]{geometry}

\usepackage[colorlinks=true, pdfstartview=FitV, linkcolor=blue, citecolor=blue, urlcolor=blue, breaklinks=true]{hyperref}
\usepackage{amssymb,amscd,graphics, amsfonts, multicol}
\usepackage{graphics}
\usepackage{stmaryrd}
\usepackage{DotArrow}
\usepackage{amsmath, amsthm,wasysym}
\usepackage{epsf}
\usepackage{xypic}
\numberwithin{equation}{section}
\usepackage{tikz-cd}
\usepackage{color}
\usepackage[normalem]{ulem}
\theoremstyle{plain}

\newtheorem{theorem}{Theorem}[section]
\newtheorem{corollary}[theorem]{Corollary}
\newtheorem{proposition}[theorem]{Proposition}
\newtheorem{lemma}[theorem]{Lemma}

\theoremstyle{definition}

\newtheorem{remark}[theorem]{Remark}

\newtheorem{example}[theorem]{Example}
\newtheorem{definition}[theorem]{Definition}
\definecolor{fondo}{rgb}{0.898,0.996,0.898}

\newcommand{\Klim}{\mathop {\rm Klim\,}}
\newcommand{\R}{{\mathbb R}}
\newcommand{\Q}{{\mathbb Q}}

\newcommand{\N}{{\mathbb N}}

\title[Quasi-valuations from GKZ cones]{Quasi-valuations arising from higher rank Gelfand-Kapranov-Zelevinsky cones}
\author{Rocco Chiriv\`i}
\address{Dipartimento di Matematica e Fisica ``Ennio De Giorgi'', Universit\`a del Salento, Lecce, Italy}
\email{rocco.chirivi@unisalento.it}

\author{Martina Costa Cesari}
\address{European Research Council Executive Agency, Brussels, Belgium}
\email{martina.costa.cesari@live.it}

\author{Xin Fang}
\address{Lehrstuhl f\"ur Algebra und Darstellungstheorie, RWTH Aachen, Pontdriesch 10-16, 52062 Aachen, Germany}
\email{xinfang.math@gmail.com}

\author{Peter Littelmann}
\address{Department Mathematik/Informatik, Universit\"at zu K\"oln, 50931, Cologne, Germany}
\email{peter.littelmann@math.uni-koeln.de}

\begin{document}

\maketitle

\begin{abstract} Let $X_A$ be an embedded projective toric variety associated to a finite set $A$ of characters.
The paper is devoted to the comparison of two quasi-valuations defined on $\mathbb K[X_A]$, arising from a point $\Psi$ in the higher rank GKZ-cone: 
the push-forward quasi-valuation $\nu_\Psi$ and the GKZ-quasi-valuation $\mathcal{V}_\Psi$ defined in \cite{CCFL2}. In particular, we show that 
$\mathcal{V}_\Psi$ is the radicalization of $\nu_\Psi$, and the image of the difference function $\delta_\Psi$ is a finite set. 
Moreover, the degeneration of $X_A$ induced by $\nu_\Psi$ is described.
\end{abstract}

\section{Introduction}
Throughout the article, $\mathbb{K}$ denotes an algebraically closed field of characteristic $0$.
\subsection{Motivation}
Let $T\simeq (\mathbb K^*)^{n-1}$ be a torus,
denote its character lattice by $M$ and fix a finite subset $A=\{\chi_1,\ldots,\chi_r\}\subseteq M$. 
Let $P\subseteq M_\mathbb R:=M\otimes_{\mathbb Z}\mathbb R$ be the convex hull of $A$. Without loss of generality, 
we assume that $P$ is a full dimensional polytope. 

Let $X_A \subseteq \mathbb P(\mathbb K^A)$  be the \emph{associated embedded toric variety} (see \cite{CLS}, or Section~\ref{subsec:toric-variety}) 
and denote by $\mathbb K[X_A]$ its homogeneous coordinate ring. Given a matrix $\Psi\in M_{N,r}(\mathbb Q)$,
there are two  ways to define quasi-valuations $\nu_\Psi$ and $\mathcal V_\Psi$ on $\mathbb K[X_A]$ having values in $\mathbb Q^N$,
where $\mathbb Q^N$ is endowed with the lexicographic order:
\vskip 2pt
(I) \emph{Gr\"obner theory}: the columns of $\Psi$ are used to define a $\mathbb Q^N$-valued weight valuation $\mathfrak v_\Psi$ on 
$\mathbb{K}[\mathbb K^A]=\mathbb K[x_{\chi_1},\ldots,x_{\chi_r}]$,
the quasi-valuation $\nu_\Psi$ on $\mathbb K[X_A]=\mathbb{K}[\mathbb K^A]/I_A$ is the pushforward of this valuation. Recall that
$\mathrm{gr}_{\nu_\Psi} \mathbb K[X_A]\cong \mathbb{K}[\mathbb K^A]/\mathrm{in}_{\mathfrak v_\Psi}(I_A)$ (see, for example, \cite{KM}).

(II) \emph{Higher GKZ-cones}: the pair $(P,A)$ is a marked polytope. 
There exists a unique polytopal subdivision $\mathcal Q$ of $P$ and a unique convex upward,  piecewise affine (with respect to $\mathcal Q$) function $g_\Psi: P\rightarrow \mathbb R^N$ which satisfies the GKZ-conditions fixed by the columns of $\Psi$.
The morphism $g_\Psi$ induces a $\mathbb Q^N$-valued quasi-valuation $\mathcal V_\Psi$ on $\mathbb K[X_A]$.
\vskip 2pt
The two quasi-valuations are definitely different: for example, $\mathcal V_\Psi$ is always radical, 
i.e. $\mathcal V_\Psi(f^\ell)=\ell \mathcal V_\Psi(f)$ for all $\ell\ge 1$ and $f\in \mathbb K[X_A]\setminus\{0\}$, and the quasi-valuation $\nu_\Psi$ is far from being radical.
On the other hand, the two quasi-valuations agree on certain large subalgebras related to the
polytopal subdivision $\mathcal Q$ (Proposition~\ref{prop:inequality1}). 

The aim of this article is to compare these two quasi-valuations, \emph{i.e.} to compare the associated
graded algebras and the  values $\nu_\Psi(f)$ and $\mathcal V_\Psi(f)$
for $f\in \mathbb K[X_A]\setminus\{0\}$. In both cases the geometry of the associated graded algebra 
is closely related to the combinatorics of the regular polytopal  subdivision $\mathcal Q$ of $(P,A)$.

The  work on the connection between the two quasi-valuations was motivated by the articles
of Sturmfels \cite{Stu} and Zhu \cite{Zhu} in the case $N=1$.

\subsection{Comparison of the two quasi-valuations}
The properties of the quasi-valuation $\nu_\Psi$ are proved by comparing it with the quasi-valuation $\mathcal{V}_\Psi$. 
Such a comparison is the main theme of Section \ref{Sec:Comparison}. 

We first show that $\mathcal{V}_\Psi$ dominates $\nu_{\Psi}$ (Proposition~\ref{prop:inequality1}), i.e. $\mathcal{V}_\Psi(f)\ge \nu_{\Psi}(f)$ with respect to the lexicographic order
for all nonzero $f\in\mathbb K[X_A]$. 
Let $S$ be the $\mathbb K^*\times T$-weight monoid of  $X_A$, so we have an isomorphism  
$\mathbb{K}[X_A]\simeq \mathbb K[S]$, and the latter is naturally 
equipped with a basis $\{f_u\mid u\in S\}$. We define a \emph{difference function} by $\delta_\Psi(f_u):= \nu_{\Psi}(f_u)-\mathcal{V}_{\Psi}(f_u)$
for $u\in S$,  and for $f=\sum_{u\in S} c_{u} f_{u} \in  \mathbb K[S]\setminus\{0\}$, set $\delta_{\Psi}(f):=\min\{\delta_{\Psi}({f_u})\mid  c_{u}\not=0\}$. 
We show the following quite surprising result:  
\vskip 3pt\noindent
{\bf Finiteness Theorem} (Theorem~\ref{theorem:finiteness}). {\it
$\textrm{\rm Im\,}\delta_\Psi=\{\delta_\Psi(f)\mid f\in \mathbb K[S], f\not=0\}\subseteq \mathbb Q^N$, the image of the difference function, is a finite set.}
\vskip 3pt
A more precise relation between the two quasi-valuations is established using the process of radicalization. 
Such a process has been studied for $N=1$ by Samuel \cite{Sam}, Nagata \cite{Nag}, Rees \cite{R1,Rees}, Bergman \cite{B} and many others in different contexts.
Given a quasi-valuation $\nu:R\to\mathbb{R}\cup\{\infty\}$ on some $\mathbb{K}$-algebra $R$, its radicalization is a radical  
\emph{pseudo valuation} $\overline{\nu}$ 
(see Remark~\ref{remark:bergman})
defined using a limit construction: for $f\in R$ set
$$\overline{\nu}(f):=\lim_{n\to+\infty}\frac{1}{n}\nu(f^n).$$
What makes \emph{radical quasi-valuations} interesting is the following important property: 
the associated graded algebra ${\rm gr}_{\nu} R$ has no nilpotent elements!

The quasi-valuations studied in this paper take values in $\mathbb{Q}^N$. For $N\geq 2$, there is no good limit procedure in the order topology. 
We generalize the definition of radicalization to this context (Definition \ref{Def:Homogenization}) using a universal property. We also provide a limit construction for the radicalization.
To avoid the problems due
to the incompatibility of the lexicographic order and the Euclidean topology, we use the Kuratowski limit of sets (Definition~\ref{definition:kuratowski:limit:radicalization}).
We show that the definition via a universal property and the construction via the Kuratowski limit are equivalent and prove:
\vskip 3pt\noindent
{\bf Radicalization Theorem} (Theorem~\ref{mathcal:V:is:the:Klimit}). {\it
$\mathcal V_\Psi$ is the radicalization of $\nu_\Psi$.}
\subsection{Generic properties.} 
A particulary interesting property for quasi-valuations is to be of full rank, i.e. the leaves are at most one-dimensional. We show (see Proposition~\ref{prop:generic:full:rank}): 
if $N$ is large, then there exists an open and dense subset (in the Euclidean topology) $U\subseteq M_{N,r}(\mathbb R)$
such that $\Psi\in U$ implies $\Psi$ is an element in $C(\mathcal T,N)$ for a regular triangulation of $(P,A)$ and $\mathcal V_\Psi$ as well
as $\nu_\Psi$ are full rank quasi-valuations.

\subsection{Degenerations arising from $\nu_\Psi$} For $\Psi\in C(\mathcal{Q},N)$ with entries in $\mathbb{Q}$, the 
degeneration obtained from the quasi-valuation $\nu_{\Psi}$ is studied in Section \ref{two:graded:algebras}. 
The quasi-valuation is not necessarily radical, but the reduced structure of the associated graded algebra $
\mathrm{Red}(\mathrm{gr}_{\nu_\Psi}\mathbb{K} [X_A])$ is isomorphic to the Stanley-Reisner algebra associated to 
$\mathcal{Q}$ (Corollary \ref{Cor:TriangulationSR}), see Theorem \ref{coro:geometric2} for a geometric statement.
We  briefly compare the associated algebras  $\mathrm{Red}(\mathrm{gr}_{\nu_\Psi}\mathbb{K} [X_A])$
and  $\mathrm{gr}_{\mathcal V_\Psi}\mathbb{K} [X_A]$.
\subsection{Outline of the paper}
We start by recalling the construction of the push-forward quasi-valuation in Section~\ref{Sec:Quasival}, 
the higher rank GKZ-cones in Section \ref{Sec:GKZ}, and the toric variety in Section~\ref{subsec:toric-variety}. 
The two quasi-valuations $\nu_\Psi$ and $\mathcal{V}_\Psi$ are defined in Section~\ref{Sec:Comparison} and it is shown 
that the image of the difference function $\delta_\Psi$ is a finite set. The entire Section~\ref{Sec:Radicalization} is devoted to 
the study of the radicalization of $\nu_\Psi$. In Section~\ref{regular:div:sub:and:fans} we show that for $N$ large a generic matrix $\Psi\in M_{N,r}(\mathbb Q)$
is an element in a higher GKZ-cone $C(\mathcal T,N)$ associated to a regular triangulation and $\mathcal V_\Psi$ and $\nu_\Psi$ are a full rank quasi-valuations.
In Section~\ref{two:graded:algebras} we discuss the degeneration arising from the quasi-valuation $\nu_\Psi$.
%%%%%%%%%%%%%%%%%%%%%%%%%%%%%%%
\subsection{Acknowledgements}
The work of R.C. is partially supported by PRIN 2022 S8SSW2 ``Algebraic and geometric aspects of Lie theory" (CUP I53D23002410006). The work of M.C.C. is partially founded by PRIN 2022 A7L229 ``ALgebraic and TOPological combinatorics" (CUP J53D23003660006). The work of X.F. is funded by the Deutsche Forschungsgemeinschaft: “Symbolic Tools in Mathematics and their Application” (TRR 195, project-ID 286237555). The work of P.L. is partially supported by DFG SFB/Transregio 191 ``Symplektische Strukturen in Geometrie, Algebra und Dynamik''.

\subsection{Tool and computational resource disclosure:} During the preparation of this manuscript various AI tools have been used for bibliographical research only.

\subsection{Disclaimer}
The views expressed are purely those of the authors and may not in any circumstances be regarded as stating an official position of the European Research Council Executive Agency and the European Commission.
%%%%%%%%%%%%%%%%%%%%%%%%%%%%%%%
%%%%%%%%%%%%%%%%%%%%%%%%%%%%%%%
\section{Push-forward quasi-valuations}\label{Sec:Quasival}
\subsection{Generalities on quasi-valuations}\label{SubSec:2.1}
Let $\mathfrak S=\mathbb{K}[x_1,\ldots,x_r]$ be a polynomial ring, let $I\subseteq \mathfrak S$ 
be a homogeneous radical ideal and let $R:=\mathfrak S/I$ be the quotient algebra with quotient morphism $\rho:\mathfrak S\rightarrow R$. 

Fix $N\geq 1$. We endow the additive group $(\mathbb Q^N,+)$ with the lexicographic order. The order is compatible with the group structure of $(\mathbb Q^N,+)$ and multiplication by positive rational numbers. To simplify the notation, we often tacitly add an element $\infty$ to the ordered group $\mathbb{Q}^N$ which is assumed to be larger than any other element, and any element, when added to $\infty$, equals $\infty$.

\begin{definition}\label{defn:quasi:valuation}
A \emph{quasi-valuation} on $R$ with values in the totally ordered group $(\mathbb Q^N,+)$ is a map $\nu: R\to \mathbb Q^N\cup\{\infty\}$ such
that for any $x,y\in R$ and $\lambda\in\mathbb{K}^*$:
\begin{enumerate}
\item[(0)] $\nu(x) = \infty$ if and only if $x=0$;
\item[(1)] $\nu(x + y) \ge \min\{\nu(x), \nu(y)\}$ (minimum property);
\item[(2)]  $\nu(\lambda x) = \nu(x)$;
\item[(3)]  $\nu(xy) \ge \nu(x) + \nu(y)$ (super-additivity).
\end{enumerate}
\end{definition}

Property (3) implies $\nu(x^m)\ge m\nu(x)$ for $m\in \mathbb N$. The quasi-valuation $\nu$ is called \emph{radical} if $\nu(x^m)=m\nu(x)$ for all $m\in\mathbb N$.  If $\nu$ is additive, i.e.  $\nu(xy)= \nu(x) + \nu(y)$ for all $x,y \in R$, then it is called a \emph{valuation}.
\vskip 5pt
\textit{Throughout the following we assume the quasi-valuation to be \emph{discrete}, \textit{i.e.}, the image, without $\infty$, is a discrete subset of $\mathbb Q^N$. }
\vskip 5pt

Quasi-valuations are closely related to filtrations on algebras. Given a quasi-valuation $\nu: R\rightarrow \mathbb Q^N\cup\{\infty\}$ on the $\mathbb K$-algebra $R$, we define the associated filtration $\mathcal F_\nu=\{\mathcal F_{\ge \mathbf{a}}\}_{\mathbf{a}\in\mathbb Q^N}$ by the subspaces:
$$\mathcal F_{\ge \mathbf a}= \{f\in R\mid \nu(f)\ge \mathbf{a}\}\ \ \text{and}\ \ 
\mathcal F_{> \mathbf a}= \{f\in R\mid \nu(f)> \mathbf{a}\}.$$
The filtration is multiplicative because  $\nu$ is a quasi-valuation:
$\mathcal F_{\ge \mathbf a}\cdot \mathcal F_{\ge \mathbf a'}\subseteq \mathcal F_{\ge \mathbf a+\mathbf a'}$. The subquotients $\mathcal F_{\ge \mathbf a}/\mathcal F_{> \mathbf a}$, $\mathbf{a}\in\mathbb Q^N$, are called \emph{leaves} of the filtration. 

\begin{definition}\label{definition:associated:graded:algebra}\rm
The \emph{associated graded algebra} is denoted $\mathrm{gr}_\nu R
=\bigoplus_{\mathbf a\in\mathbb{Q}^N}\mathcal F_{\ge\mathbf a}/\mathcal F_{>\mathbf a}$.
\end{definition}

Quasi-valuations induce algebra filtrations, but under certain conditions it works the other way round too. For the following see \cite{KM}, where the construction is discussed in a more general framework.  Assume $R$ is endowed with a  decreasing algebra filtration $\mathcal F := \{ \mathcal F_{\mathbf{a}}\}_{\mathbf a\in \mathbb Q^N}$ by $\mathbb K$-vector subspaces  such that for any $0 \not = f \in R$ there exists $\mathbf a \in  \mathbb Q^N$ such that $f \in  \mathcal F_{\mathbf{a}}\setminus \bigcup_{\mathbf{a}' > \mathbf{a}} \mathcal F_{\mathbf{a}'}$. Then the function $\nu_{\mathcal{F}}:R  \rightarrow  \mathbb Q^N\cup\{\infty\}$ 
defined by $\nu_{\mathcal{F}}(0)=\infty$ and for $f\neq 0$,
$$\nu_{\mathcal{F}} (f) := \max\{ \mathbf{a} \in \mathbb Q^N \mid f \in  \mathcal F_{\mathbf{a}}\} $$
is a quasi-valuation. The two constructions of $\mathcal F_\nu$ and $\nu_\mathcal F$ are inverse to each other when $\nu$ is discrete.

\subsection{Push-forward quasi-valuations}\label{Sec:pushforwardqval}

We fix two integers $N\geq 1$ and $r\geq 1$. 

Let $\Psi\in M_{N,r}(\mathbb{Q})$ be a matrix.  We define a map $\mathfrak{v}_\Psi: \mathbb K[x_1,\ldots,x_r] \rightarrow \mathbb Q^N\cup\{\infty\}$
as follows: for a monomial $\underline x^{\alpha}=x_{\chi_1}^{\alpha_1}\cdots x_{\chi_r}^{\alpha_r}$ we set 
$\mathfrak{v}_\Psi(\underline x^{\alpha}):=\Psi\cdot{\alpha}$, the product of the matrix with the column vector $\alpha$,
and set $\mathfrak{v}_{\Psi}(0)=\infty$. We extend the map to the polynomial ring by the rule:
for a polynomial $f=\sum_{\alpha\in\mathbb{N}^r} a_{\alpha} {\underline x}^{\alpha}\in \mathbb K[x_{\chi_1},\ldots,x_{\chi_r}]\setminus \{0\}$ set:
$$\mathfrak{v}_\Psi(f)=\min\{\Psi\cdot{\alpha}\mid a_{\alpha}\not=0\}.$$

It is easy to check that $\mathfrak{v}_\Psi$ is a valuation. The matrix $\Psi$ is called the \emph{weighting matrix}.
The valuation $\mathfrak{v}_\Psi$ induces a filtration $\mathcal F_{\mathfrak{v}_\Psi}$ on $\mathbb K[x_1,\ldots,x_r]$, 
denote by $\rho_*\mathcal F_{\mathfrak{v}_\Psi}$ the push-forward filtration on $R$ and by 
$$\nu_\Psi: R\rightarrow \mathbb Q^N\cup\{\infty\}$$
the associated quasi-valuation on $R$ (see Section~\ref{SubSec:2.1}, the proof that it is well-defined is straightforward). The quasi-valuation $\nu_\Psi$ is said to be \textit{induced by the weighting matrix $\Psi$}. The quasi-valuation can be computed (see, for example, \cite{KM}) as follows:
\begin{equation}\label{Groebnerquasivaluation1}
\nu_\Psi(f)=\max\{\mathfrak{v}_\Psi(\tilde f)\mid  \tilde f\in \mathbb K[x_1,\ldots,x_r],\ \rho(\tilde f)=f\}.
\end{equation}

\begin{remark}
In general, there may exist $f\neq 0$ but $\nu_{\Psi}(f)=\infty$ (see \cite{KM} for a more general discussion). Nevertheless, in this paper we will only consider the case where $I$ is a homogeneous toric ideal, in this case we have: for any $f\neq 0$ one has $\nu_{\Psi}(f)\neq \infty$, 
so $\nu_{\Psi}$ is a quasi-valuation in the sense of Definition \ref{defn:quasi:valuation}.
\end{remark}

\section{Higher rank GKZ-cones}\label{Sec:GKZ}

In this section we briefly recall the construction of the higher rank GKZ-cones in \cite{CCFL2}. The goal is to specify where the matrix $\Psi$ comes from.

Let $A=\{v_1,\ldots,v_r\}\subseteq\mathbb{R}^{n-1}$ be a finite set and let $P:=\mathrm{conv}(A)$ be the corresponding polytope in $\mathbb{R}^{n-1}$. Without loss of generality we assume that $P$ is of full dimension. The pair $(P,A)$ is called a marked polytope. We will usually identify $P$ with its image under the map $\mathbb{R}^{n-1}\to\mathbb{R}^n$, $u\mapsto (1,u)$. Let $K(P)\subseteq\mathbb{R}^n$ be the cone over $P$.

Let $\mathcal{Q}:=(Q_i,A_i)_{i\in I}$ be a polytopal subdivision of $(P,A)$ by marked polytopes $(Q_i,A_i)$ (see \cite[Definition 3.1]{CCFL2} for the definition). When saying $Q\in\mathcal{Q}$, we mean that $Q=Q_i$ for some $i\in I$. We set $A_\mathcal{Q}:=\bigcup_{i\in I}A_i$.

\begin{definition}\label{Def:Mapg}
A map $g:K(P)\to\mathbb{R}^N$ is called
\begin{enumerate}
\item \emph{$\mathcal{Q}$-piecewise linear} if $g$ is linear on $K(Q)$ for all $Q\in\mathcal{Q}$;
\item \emph{convex upward} if $g$ is continuous and for any $u,v\in K(P)$ and $0\leq t\leq 1$, $g(tu+(1-t)v)\geq tg(u)+(1-t)g(v)$.
\end{enumerate}
\end{definition}

If $g:K(P)\to\mathbb{R}^N$ is $\mathcal{Q}$-piecewise linear, for any $Q\in\mathcal{Q}$, the restriction of $g$ to $K(Q)$ coincides with the restriction $\psi_Q|_{K(Q)}$ for a unique linear map $\psi_Q:\mathbb{R}^n\to\mathbb{R}^N$.

\begin{proposition}[{\cite[Proposition 3.9]{CCFL2}}]\label{Prop:ConvexUpward}
Let $g:K(P)\to\mathbb{R}^N$ be a $\mathcal{Q}$-piecewise linear map. Then $g$ is convex upward if and only if for any $u\in K(P)$, 
$$g(u)=\min\{\psi_Q(u)\mid Q\in \mathcal{Q}\}$$ 
where the minimum is taken with respect to the lexicographic order on $\mathbb{R}^N$.
\end{proposition}

When $v=v_i\in A$, we denote by $\Psi(v)$ the $i$-th column of the matrix $\Psi\in M_{N,r}(\mathbb{R})$.

\begin{definition}[{\cite[Definition 3.13]{CCFL2}}]
The \emph{(closed) GKZ-cone} $\overline{C(\mathcal{Q},N)}$ consists of matrices $\Psi\in M_{N,r}(\mathbb{R})$ such that there exists a $\mathcal{Q}$-piecewise linear and convex upward map $g:K(P)\to\mathbb{R}^N$ with the following properties:
\begin{enumerate}
\item for any $v\in A_\mathcal{Q}$, $g(v)=\Psi(v)$;
\item for any $v\in A\setminus A_\mathcal{Q}$, $g(v)\geq \Psi(v)$.
\end{enumerate}
\end{definition}

The map $g$ in the definition is unique \cite[Proposition 3.14]{CCFL2}, it will be denoted by $g_\Psi$. The closed GKZ-cone is closed in the product order topology on $M_{N,r}(\mathbb{R})$, and it is a $\mu$-polyhedral cone \cite[Proposition 3.14, Appendix]{CCFL2}.

\begin{definition}[{\cite[Definition 3.18]{CCFL2}}]\label{Def:OpenGKZ}
The \emph{(open) GKZ-cone} $C(\mathcal{Q},N)$ consists of matrices $\Psi\in \overline{C(\mathcal{Q},N)}$ such that 
\begin{enumerate}
\item the domains of linearity of $g_\Psi$ are exactly the polytopes $\{Q_i\}_{i\in I}$;
\item for any $v\in A\setminus A_\mathcal{Q}$,
$g_\Psi(v)> \Psi(v)$.
\end{enumerate}
\end{definition}

In the definition, a domain of linearity of $g_\Psi$ is a domain $D\subseteq P$ such that $g_\Psi|_{K(D)}$ is linear and $D$ is maximal with respect to this property.

The set of $\mu$-polyhedral cones 
$$\{\overline{C(\mathcal{Q},N)}\mid \mathcal{Q}\text{ is a polytopal subdivision of $P$}\}$$
forms a complete fan of $\mu$-polyhedral cones in $M_{N,r}(\mathbb{R})$, called the higher rank GKZ-fan. If $N=1$, then the higher rank GKZ-fan coincides with the usual GKZ-fan \cite{GKZ}.

%%%%%%%%%%%%%%%%%%%%%%%%%%%%%%%%
%%%%%%%%%%%%%%%%%%%%%%%%%%%%%%
\section{Toric varieties}\label{subsec:toric-variety}
%%%%%%%%%%%%%%%%%%%%%%%%%%%%%%%%
%%%%%%%%%%%%%%%%%%%%%%%%%%%%%%%%
The results presented in this section can be found in \cite{CLS}.

Let $T\simeq (\mathbb K^*)^{n-1}$ be a torus and denote the character lattice of $T$ by $M$. 
Let $A=\{\chi_1,\ldots,\chi_r\}$ be a subset of $M$ and denote by $P\subseteq M_\mathbb R:=M\otimes_{\mathbb Z}\mathbb R$ the convex hull of $A$. 
Without loss of generality, we assume that $P$ is a full dimensional polytope. Let $\{e_\chi\mid \chi\in A\}\subseteq \mathbb K^A$  be the standard 
basis of $V:=\mathbb K^A$. Recall that we look at both, $A$ and $P$, as being embedded in $\mathbb{R}^n$.

The \textit{embedded toric variety $X_{A}\subseteq \mathbb P(V)$} (see \cite[Definition 2.1.1]{CLS}) is defined as the Zariski closure of the image of the  map 
$\iota$:
$$
\iota:T \rightarrow \mathbb P(V),\quad t \mapsto \left[\sum_{\chi\in A} \chi(t) e_\chi\right].
$$
The variety  $X_{A}$ is not necessarily normal, and it is a toric variety in the usual sense for a torus which might be a finite quotient of $T$. 

We consider the affine picture: denote by $\hat X_{A}\subseteq V$ the affine cone over  $X_{A}$. Set $\hat T:=\mathbb K^*\times T$: it is a torus with character lattice $\mathbb Z\times M$. Let $\hat\iota:\hat T\rightarrow V$ be the map $(c,t)  \mapsto \sum_{\chi\in A} \chi(t) ce_\chi$. Then $\hat X_{A}$ is the closure of the image of $\hat\iota$.

For $\chi\in A$, write $x_{\chi}\in (\mathbb{K}^A)^*$ for the  function dual to $e_\chi$. The ring of polynomial functions on $V=\mathbb K^A$ is identified with the polynomial ring $\mathbb{K}[x_{\chi_1},\ldots,x_{\chi_r}]$.

The homogeneous coordinate ring $\mathbb K[X_{A}]$ of the embedded variety $X_{A}\subseteq \mathbb P(V)$ and the coordinate ring $\mathbb K[\hat X_{A}]$ of the affine cone $\hat X_{A}$ coincide as rings. We stick to the notation $\mathbb K[X_A]$. The irreducibility of $\hat X_{A}$ implies that $\mathbb K[X_A]$ is an integral domain. It is naturally graded: 
$$\mathbb K[X_A]=\bigoplus_{m\ge 0}\mathbb K[X_A]_m.$$

Let $K(P)\subseteq \mathbb R\oplus M_\mathbb R\simeq \R^n$ be the cone over the polytope $P$, and let $S\subseteq K(P)$ be the monoid generated by $A$: we have $S\subseteq K(P)\cap (\mathbb Z\times M)$. Each $u\in S$ can be written as a non-negative integral linear combination $u= \alpha_1(1,\chi_1)+\ldots +\alpha_r(1,\chi_r)$ of elements in $A$. The monomial $x_{\chi_1}^{\alpha_1}\cdots x_{\chi_r}^{\alpha_r}$ in $\mathbb K[V]$ is a homogeneous $\hat T$-eigenvector of degree $d_u:=\alpha_1+\ldots+\alpha_r$. Its restriction $f_u=x_{\chi_1}^{a_1}\cdots x_{\chi_r}^{a_r}\vert_{\hat X_{A}}\in \mathbb K[X_A]$ is non-zero, it is a $\hat T$-eigenvector of degree $d_u$ and has $T$-character $\eta_u=\alpha_1\chi_1+\ldots+\alpha_r\chi_r$. 
The set $\{f_{u}\mid u\in S \}$ forms a basis for $\mathbb K[X_A]$. The functions $f_u$ depend only on $u$ and not on the decomposition $u= \alpha_1(1,\chi_1)+\ldots +\alpha_r(1,\chi_r)$ of $u$.

We denote by  $I_A\subseteq \mathbb K[V]$ the vanishing ideal of $X_A$ in $\mathbb P(V)$.

%%%%%%%%%%%%%%%%%%%%%%%%%%%%
%%%%%%%%%%%%%%%%%%%%%%%%%%%%
\section{Comparison of two quasi-valuations}\label{Sec:Comparison}
%%%%%%%%%%%%%%%%%%%%%%%%%%%%
%%%%%%%%%%%%%%%%%%%%%%%%%%%%

In this section, for $\Psi\in M_{N,r}(\mathbb{Q})$, we study two quasi-valuations $\mathcal{V}_\Psi$ and $\nu_\Psi$ on the homogeneous coordinate ring $\mathbb{K}[X_A]$: 
$\mathcal{V}_\Psi$ has been defined in \cite{CCFL2}, and $\nu_\Psi$ is a push-forward quasi-valuation. We study the difference function $\delta_\Psi$
which is defined for $u\in S$ by $ \delta_\Psi(f_u):=\nu_\Psi(f_u)-\mathcal V_\Psi(f_u)$.
The goal is to show that the image of $\delta_\Psi$ is a finite set.

%%%%%%%%%%%%%%%%%%%%%%%%%%%%%%%%%%%%%%%
\subsection{The quasi-valuation $\nu_\Psi$}\label{sec:quasi:valuation}
%%%%%%%%%%%%%%%%%%%%%%%%%%%%%%%%%%%%%%%

Let $X_A\hookrightarrow \mathbb P(V)$ be an embedded toric variety as described in Section~\ref{subsec:toric-variety}. The homogeneous coordinate ring $\mathbb K[X_A]$  is a $\hat T$-equivariant quotient $\rho:\mathbb K[x_{\chi_1},\ldots,x_{\chi_r}]\rightarrow \mathbb K[X_A]$ of the polynomial ring. Using the construction in Section \ref{Sec:pushforwardqval}, we obtain a valuation 
$$\mathfrak{v}_\Psi:\mathbb K[x_{\chi_1},\ldots,x_{\chi_r}]\to\mathbb{Q}^N\cup\{\infty\}$$ 
and the associated push-forward quasi-valuation 
$$\nu_\Psi:  \mathbb K[X_A]\rightarrow \mathbb Q^N\cup\{\infty\}.$$

For $\alpha=(\alpha_1,\ldots,\alpha_r)\in\mathbb{N}^r$, we set $\underline{x}^\alpha:=x_{\chi_1}^{\alpha_1}\cdots x_{\chi_r}^{\alpha_r}$.

\begin{definition}
For $u\in S$, we define the \emph{representing set} of $u$ to be
$$\mathrm{Rep}_{u}:=\{ \underline x^{\alpha}\in \mathbb K[x_{\chi_1},\ldots,x_{\chi_r}]\mid \rho(\underline x^{\alpha})=f_{u}\}.$$
\end{definition}

The set $\mathrm{Rep}_{u}$ consists of monomials $\underline x^{\alpha}$ in the pre-image of $f_u$ under the map $\rho$. 
Since the degree of $f_u$ and  $\underline x^{\alpha}$ have to coincide, the set is finite.

\begin{proposition}\label{proposition:nu:Psi:max:monomial}
For $u\in S$ and $f=\sum_{u\in S} a_{u} f_{u} \in  \mathbb K[X_A]$, $f\not=0$, we have:
\begin{enumerate}
\item[{\rm (i)}]
$\nu_\Psi(f_{u})=\max\{ \mathfrak{v}_\Psi(\underline x^{\alpha})\mid \underline x^{\alpha}\in \mathrm{Rep}_{u}\}$;
\item[{\rm (ii)}] 
$\nu_\Psi(f)=\min\{\nu_\Psi(f_{u})\mid a_{u}\neq 0\}$.
\end{enumerate}
\end{proposition}

\begin{proof}
The set $\textrm{Rep}_{u}$ is finite, so it makes sense to define 
$$\mathfrak{m}_{u}:=\max\{ \mathfrak{v}_\Psi(\underline x^{\alpha})\mid \underline x^{\alpha}\in \textrm{Rep}_{u}\}.$$ 
By definition (see \eqref{Groebnerquasivaluation1}) one has $\nu_\Psi(f_{u})\ge \mathfrak{m}_{u}$.  Let $\tilde f=\sum_\delta c_\delta \underline{x}^\delta\in  \mathbb K[x_{\chi_1}, \ldots,x_{\chi_r}]$ be such that $\rho(\tilde f)=f_{u}$ and $\mathfrak{v}_\Psi(\tilde f)>\mathfrak m_{u}$.

By the definition of $\mathfrak{v}_\Psi$ we have $\mathfrak{v}_\Psi(\tilde f)=\min\{ \mathfrak{v}_\Psi(\underline{x}^\delta)\mid c_\delta\not=0\}$. So $\mathfrak{v}_\Psi(\tilde f)>\mathfrak m_{u}$ implies $\mathfrak{v}_\Psi(\underline{x}^\delta)>\mathfrak m_{u}$ for all $c_\delta\not=0$, and hence 
$\underline{x}^\delta\not\in \textrm{Rep}_{u}$ for all $c_\delta\not=0$.
But this implies $\rho(\underline{x}^\delta)\not=f_{u}$ for all $c_\delta\not=0$,
contradicting the assumption  $\rho(\tilde f)=f_{u}$, which proves (i).

To prove (ii),  set $\mathfrak m_f:=\min\{\nu_\Psi(f_{u})\mid a_{u}\not=0\}$. By the minimum property of a quasi-valuation we know $\nu_\Psi(f)\ge\mathfrak m_f$. Fix $u_0$ such that $a_{u_0}\not=0$ and $\mathfrak m_f=\nu_\Psi(f_{u_0})$.

Let $\tilde f=\sum_\delta d_\delta \underline{x}^\delta\in  \mathbb K[x_{\chi_1},\ldots,x_{\chi_r}]$ be such that $\rho(\tilde f)=f$ and assume $\mathfrak{v}_\Psi(\tilde f)>\mathfrak m_{f}$. By the definition of $\mathfrak{v}_\Psi(\tilde f)$, this implies $\mathfrak{v}_\Psi(\underline{x}^\delta)>\mathfrak m_{f}$ for all $d_\delta\not=0$ and hence $\rho(\underline{x}^\delta)\not=f_{u_0}$ for all $d_\delta\not=0$. But this contradicts the assumption  $\rho(\tilde f)=f$, which proves (ii).
\end{proof}

\subsection{The quasi-valuation $\mathcal{V}_\Psi$}

We briefly recall the construction of the quasi-valuation $\mathcal{V}_\Psi$ in \cite{CCFL2}.

Fix a matrix $\Psi\in M_{N,r}(\mathbb{Q})$. Since the higher rank GKZ-fan is complete, there exists a polytopal subdivision $\mathcal{Q}$ such that $\Psi\in C(\mathcal{Q},N)$. Let $g_\Psi$ be the unique $\mathcal{Q}$-piecewise linear map defined in Section \ref{Sec:GKZ}.

By Proposition~\ref{Prop:ConvexUpward}, $g_{\Psi}$ is the minimum
over a finite number of linear maps $\psi_Q:\mathbb R^n\rightarrow \mathbb R^N$, where $Q$ is running in the set of polytopes in the polytopal subdivision $\mathcal Q$. By assumption, $\Psi$ has entries in $\mathbb{Q}$, so by construction
we get for every marked polytope $(Q_i,A_i)$ in the polytopal subdivision $\mathcal Q$ an induced linear map $\psi_{Q_i}:\mathbb Q^n=\mathbb Q\oplus M_\mathbb Q\rightarrow \mathbb Q^N$ which is uniquely determined by the condition: if $\chi_j\in A_i$ for some $1\leq j\leq r$, then $\psi_{Q_i}(1,\chi_j)=\Psi_j$, the $j$-th column of $\Psi$.

The semigroup $S\subseteq K(P)$ is an indexing system for the  basis $\{f_{u}\mid u\in S \}$ of the homogeneous coordinate ring $\mathbb K[X_A]$ (see Section~\ref{subsec:toric-variety}). 

\begin{proposition}[{\cite[Proposition 4.8]{CCFL2}}]\label{proposition:quasi:valuation}
The map $\mathcal V_\Psi: \mathbb K[X_A]\rightarrow \mathbb Q^N\cup\{\infty\}$ defined  for $f=\sum_{u\in S} a_{u}f_{u}\neq 0$ by  
\begin{equation}\label{quasi-one}
\mathcal V_\Psi(f):= \min\{\psi_Q(u)\mid Q\in\mathcal Q,  a_{u}\not=0\}= \min\{g_{\Psi}(u)\mid  a_{u}\not=0\},
\end{equation}
is a radical quasi-valuation.
\end{proposition}

The convex upward property of $g_{\Psi}$ (see Definition \ref{Def:Mapg}) turns into the super-additivity property for $\mathcal V_\Psi$. The minimum property of the quasi-valuation can be made more precise in the following lemma.

\begin{definition}
For $f=\sum_{u\in S} a_{u}f_{u}\neq 0$ denote by $\Delta_f\subseteq \mathbb R\oplus M_\mathbb R$ the polytope obtained as the convex hull of the set $\{u\mid a_{u}\not=0\}$. Let $\frak V_f$ be the set of vertices of $\Delta_f$.
\end{definition}

\begin{lemma}[{\cite[Lemma 4.9]{CCFL2}}]\label{lemma:extremal:value}
For $f=\sum_{u\in S} a_u f_{u}\in  \mathbb K[X_A]\setminus\{0\}$ one has
$$\mathcal V_\Psi(f)= \min\{g_\Psi(u)\mid u\in \Delta_f\}= \min\{\mathcal V_\Psi(f_{u})\mid u\in \frak V_f\}.$$
\end{lemma}

\subsection{First comparison of the quasi-valuations}

In this subsection we show that the quasi-valuation $\mathcal{V}_{\Psi}$ always dominates $\nu_{\Psi}$. To refine this comparison, natural subalgebras of $\mathbb{K}[\hat{X}_A]$ will be introduced such that both quasi-valuations coincide on these subalgebra.

\begin{definition}\label{defn:submonoides}\rm
For a polytope $Q\in\mathcal Q$ let $S_Q=S\cap K(Q)$ be the intersection of $S$ with the cone $K(Q)$ over $Q$, and let $S^1_Q\subseteq S_Q$ be the \emph{submonoid generated by $A_{Q}$}. 
\end{definition}

We can identify $\mathbb K[X_A]$ with the monoid algebra 
$\mathbb K[S]$, so the submonoids $S_Q$ and $S_Q^1$ define  natural
subalgebras $\mathbb K[S_Q^1]\subseteq \mathbb K[S_Q]\subseteq \mathbb K[X_A]$. 

\begin{lemma}\label{lemma:stretch:gives:S101}
There exists  $\ell\ge 1$ such that for all $u\in S$, $\ell u\in S_Q^1$ for some $Q\in\mathcal Q$.
\end{lemma}

\begin{proof}
Let $Q\in \mathcal Q$ be such that  $u\in K(Q)\cap S$. The monoid $S_Q$ is finitely generated, let $G_Q$ be a generating system. The vertices of $Q$ are contained in $A_Q$, so every element in $G_Q$ can be written as a non-negative rational linear combination of the elements in $A_Q$. Let $\ell_Q\in\mathbb N$ be such that the multiplication with $\ell_Q$ turns all these rational linear combinations into integral linear combinations. It follows that $\ell_Q u\in S^1_Q$ for all $u\in S_Q$. Now $\ell=\mathrm{l.c.m.}\{\ell_Q\mid Q\in\mathcal Q\}$, the least common multiple, has the desired property.
\end{proof}

\begin{lemma}\label{lemma_finite_generation} 
The inclusion $\mathbb K[S^1_Q]\hookrightarrow \mathbb K[S_Q]$ makes $\mathbb K[S_Q]$ into a finitely generated $\mathbb K[S^1_Q]$-module.
\end{lemma}

\begin{proof}
Let $\tilde S^1_Q\subseteq \mathbb Z\oplus M$
be the saturation of the monoid $S^1_Q$. Lemma~\ref{lemma:stretch:gives:S101} shows: $S^1_Q\subseteq S_Q\subseteq \tilde S^1_Q$.
Since $\mathbb K[\tilde S^1_Q]$ is a finitely generated module over the latter,
the intermediate module $\mathbb K[S_Q]$ is finitely generated too.
\end{proof}

\begin{definition}\rm
The \emph{support of} $\underline{x}^\alpha = x_{\chi_1}^{\alpha_1}\cdots x_{\chi_r}^{\alpha_r} \in \mathbb K[x_{\chi_1},\ldots,x_{\chi_r}]$ is the subset of $A$ defined by: $\mathrm{supp\,} \underline{x}^\alpha:=\{\chi_i\mid \chi_i\in A, \alpha_i>0\}$. We say that $\underline{x}^\alpha\in\mathbb K[x_{\chi_1},\ldots,x_{\chi_r}]$ has support in a polytope $Q\in\mathcal Q$ if $\mathrm{supp\,} \underline{x}^\alpha \subseteq Q$. Similarly, we say that $\underline{x}^\alpha$ has support in  $A_Q$ if $\mathrm{supp\,} \underline{x}^\alpha\subseteq A_Q$.
\end{definition}

\begin{proposition}\label{prop:inequality1}
\begin{itemize}
\item[{\rm (i)}] For all $f\in \mathbb K[X_A]\setminus\{0\}$, $\mathcal V_\Psi(f)\ge \nu_\Psi(f)$. 
\item[{\rm (ii)}]  For any $u\in S$: $\mathcal V_\Psi(f_{u})= \nu_\Psi(f_{u})$ if and only if $u\in S^1_Q$ for some $Q\in\mathcal Q$.
\item[{\rm (iii)}] Given $Q\in\mathcal Q$, one has $\mathcal V_\Psi(f)= \nu_\Psi(f)$ for all $f\in \mathbb K[S^1_Q]\setminus\{0\}$.
\end{itemize}
\end{proposition}
\begin{proof}
We start by proving (i). Fix $u\in S$ and denote by $\Psi_1,\ldots,\Psi_r$ the columns of the matrix $\Psi$. Let $\underline x^{\alpha}=x_{\chi_1}^{\alpha_1}\cdots x_{\chi_r}^{\alpha_r}\in\mathrm{Rep}_u$. It follows $f_{u}=f^{\alpha_1}_{\chi_1}\cdots f^{\alpha_r}_{\chi_r}$ and hence
\begin{equation}\label{equation:inequlaities:quasi-valuations}
\mathcal V_\Psi(f_{u})\ge \sum_{i=1}^r \alpha_i\mathcal V_\Psi(f_{\chi_i})\ge\sum_{i=1}^r \alpha_i \Psi_i =\mathfrak{v}_\Psi(\underline x^{\alpha}).
\end{equation}
Proposition~\ref{proposition:nu:Psi:max:monomial} implies 
$$\nu_\Psi(f_{u})=\max\{ \mathfrak{v}_\Psi(\underline x^{\alpha})\mid \underline x^{\alpha}\in \mathrm{Rep}_u\},$$ 
which shows: $\mathcal V_\Psi(f_{u})\ge \nu_\Psi(f_{u})$ for all $u\in S$. Next let $f=\sum_{u\in S} a_uf_u\neq 0$, and let $u_0$ be such that $a_{u_0}\not=0$ and (Proposition~\ref{proposition:quasi:valuation})
$\mathcal V_\Psi(f)=\min\{\mathcal V_\Psi(f_u)\mid a_u\not=0\}=\mathcal V_\Psi(f_{u_0})$.
It follows by Proposition~\ref{proposition:nu:Psi:max:monomial}:
$$\mathcal V_\Psi(f)=\mathcal V_\Psi(f_{u_0})\ge \nu_\Psi(f_{u_0})\ge  \min\{\nu_\Psi(f_u)\mid a_u\not=0\}= \nu_\Psi(f).$$

To prove part (ii), recall: if $\chi_j\in A_{\mathcal Q}$, then 
$$\mathcal V_\Psi(\rho(x_{\chi_j}))=\mathcal V_\Psi(f_{\chi_j})=g_{\Psi}(\chi_j)=\Psi_j=\mathfrak v_\Psi(x_{\chi_j}).$$
If $\chi_j\not\in A_{\mathcal Q}$, then $\mathcal V_\Psi(\rho(x_{\chi_j}))=g_{\Psi}(\chi_j)>\Psi_j=\mathfrak v_\Psi(x_{\chi_j})$. Suppose $\rho(\underline{x}^\alpha)=f_{u}$ for $u\in S$, we have 
\begin{equation}\label{series:of:inequalities1}
\mathcal V_\Psi(f_{u})=\mathcal V_\Psi(\rho(\underline{x}^\alpha))\ge \sum_{i=1}^r \alpha_i \mathcal V_\Psi(\rho(x_{\chi_i}))
\ge \sum_{i=1}^r \alpha_i \mathfrak v_\Psi(x_{\chi_i})=\mathfrak v_\Psi(\underline{x}^\alpha).
\end{equation}

If $u\in S^1_Q$ for $Q\in\mathcal Q$, then  we can write
$u=\gamma_{i_1}\chi_{i_1}+\ldots +\gamma_{i_r}\chi_{i_r}$, where $\chi_{i_1},\ldots, \chi_{i_r}\in A_Q$ and $\gamma_{i_1},\ldots,\gamma_{i_r}\in\mathbb{N}$. The monomial $\underline{x}^\gamma=\prod_{j=1}^r x_{\chi_{i_j}}^{\gamma_{i_j}}$ is in $\mathrm{Rep}_u$. The linearity of $g_\Psi$ on $K(Q)$ implies that the first inequality in  \eqref{series:of:inequalities1} becomes an equality, and $\mathrm{supp}\,\underline{x}^\gamma\subseteq A_Q$ implies that the second inequality becomes an equality. Since  $\mathcal V_\Psi(f_{u})\ge \nu_\Psi(f_{u})$ and $\nu_\Psi(f_{u})$ is the maximum of all  $\mathfrak{v}_\Psi(\underline x^{\alpha})$ with $\underline x^{\alpha}\in\mathrm{Rep}_u$ (Proposition~\ref{proposition:nu:Psi:max:monomial}), this implies $\mathcal V_\Psi(f_{u})= \nu_\Psi(f_{u})$.

Now assume $u\in S$ but for any $Q\in\mathcal{Q}$, $u\not \in S^1_Q$. Let $\underline{x}^\alpha\in\mathrm{Rep}_u$. Then for any $Q\in\mathcal{Q}$, $\mathrm{supp}\,\underline{x}^\alpha$ is not contained in $A_Q$. There are two possibilities:
\begin{enumerate}
\item[(a)] For any $Q\in\mathcal{Q}$, $\mathrm{supp}\,\underline{x}^\alpha$ is not contained in $Q$.
\item[(b)] There exists $Q\in\mathcal{Q}$ such that $\mathrm{supp}\,\underline{x}^\alpha\subseteq Q$.
\end{enumerate}
In case (a), the first inequality in \eqref{series:of:inequalities1} becomes a strict inequality since the domains of linearity of 
$g_{\Psi}$ are exactly the polytopes in $\mathcal{Q}$. In case (b), the second inequality in \eqref{series:of:inequalities1} becomes a strict inequality because of  
condition (2) in Definition \ref{Def:OpenGKZ} on the open GKZ-cones. It follows for $u\not \in S^1_Q$ : $\mathcal V_\Psi(f_{u})>\mathfrak v_\Psi(\underline{x}^\alpha)$ for all  
$\underline x^{\alpha}\in\mathrm{Rep}_u$, and hence $\mathcal V_\Psi(f_{u})> \nu_\Psi(f_{u})$.

To prove part (iii), let  $f=\sum_{u\in S^1_Q}a_u f_u$ be a non-zero element in $\mathbb K[S^1_Q]$. Part (ii) implies:
$$\nu_\Psi(f)=\min\{\nu_\Psi(f_u)\mid a_u\not=0\}=\min\{\mathcal V_\Psi(f_u)\mid a_u\not=0\}=\mathcal V_\Psi(f).$$
\end{proof}

%%%%%%%%%%%%%%%%%%%%%%%%%%
%%%%%%%%%%%%%%%%%%%%%%%%%%
\subsection{The difference map and a Finiteness Theorem}
%%%%%%%%%%%%%%%%%%%%%%%%%%
%%%%%%%%%%%%%%%%%%%%%%%%%%

Let $\Psi\in M_{N,r}(\mathbb Q)$ be in $C(\mathcal{Q},N)$ for a polytopal subdivision $\mathcal{Q}$ of $(P,A)$. As having seen in Proposition \ref{prop:inequality1}, 
the quasi-valuations $\mathcal{V}_{\Psi}$ and $\nu_{\Psi}$ differ only outside the union of the $\mathbb{K}[S_Q^1]$ for $Q\in\mathcal{Q}$. In this subsection we study this difference in detail. 

In general, the difference of two quasi-valuations is no longer a quasi-valuation, but it still makes sense to define for 
$u\in S$: $ \delta_\Psi(f_u):=\nu_\Psi(f_u)-\mathcal V_\Psi(f_u)$, and for any $f=\sum_{u\in S} c_{u} f_{u} \in  \mathbb K[S]\setminus\{0\}$,
\begin{equation}\label{equation:defining:delta}
\delta_{\Psi}(f):=\min\{\delta_{\Psi}({f_u})\mid  c_{u}\not=0\}.
\end{equation}

The main result of this subsection is:
\begin{theorem}\label{theorem:finiteness}
The image $\textrm{\rm Im\,}\delta_\Psi=\{\delta_\Psi(f)\mid f\in \mathbb K[S], f\not=0\}\subseteq \mathbb Q^N$ is a finite set.
\end{theorem}

The proof will be split into several steps. Although in general $\delta_\Psi$ does not define a quasi-valuation on all of $\mathbb K[X_A]$, we show that the map induces a quasi-valuation on certain subalgebras.

\begin{lemma}
For any $Q\in\mathcal{Q}$, the map $\delta_{\Psi}: \mathbb K[S_Q]\rightarrow\mathbb{Q}^N\cup\{\infty\}$ is a quasi-valuation.
\end{lemma}

\begin{proof}
From the definition it follows that $\delta_{\Psi}(\lambda f)=\delta_{\Psi}(f)$ for $f\in  \mathbb K[S_Q]\setminus\{0\}$ and $\lambda\in\mathbb K^*$, and $\delta_{\Psi}(f + g) \ge \min\{\delta_{\Psi}(f),\delta_{\Psi}(g)\}$.
Recall that $g_{\Psi}$ is linear on $Q$, so $\mathcal V_\Psi$ is a valuation on the subalgebra $\mathbb K[S_Q]$. The super-additivity of  $\nu_\Psi$ and the additivity of $\mathcal V_\Psi$ implies for $u,v\in S_Q$:
$$\delta_{\Psi}(f_uf_v)= \nu_\Psi(f_uf_v)-\mathcal V_\Psi(f_uf_v)\ge  \nu_\Psi(f_u) + \nu_\Psi(f_v) -\mathcal V_\Psi(f_u)-\mathcal V_\Psi(f_v)=\delta_{\Psi}(f_u)+\delta_{\Psi}(f_v).$$
For $f\in\mathbb K[S_Q]$ with $f=\sum a_uf_u$, let $\Omega_f$ be the set $\{u \ | \ a_u\neq 0\}$. Let $g_1,g_2\in\mathbb K[S_Q]$, and observe that $\Omega_{g_1g_2}\subseteq\Omega_{g_1}+\Omega_{g_2}$. Then
$$
\delta_{\Psi}(g_1g_2)=\min_{w\in\Omega_{g_1g_2}}\{\delta_{\Psi}(f_w)\}\geq \min_{u+v\in\Omega_{g_1}+\Omega_{g_2}}\{\delta_{\Psi}(f_u)+\delta_{\Psi}(f_v)\}\geq\delta_{\Psi}(g_1)+\delta_{\Psi}(g_2),
$$
so $\delta_{\Psi}$ is super-additive. Setting $\delta_{\Psi}(0)=\infty$, $\delta_{\Psi}$ defines a quasi-valuation on $\mathbb K[S_Q]$.
\end{proof}

We get an associated algebra  filtration $\mathcal F_{\delta_\Psi}=\{\mathcal F_{\ge \mathbf{a}}\}_{\mathbf{a}\in\mathbb Q^N}$ on $\mathbb K[S_Q]$ by setting
$$\mathcal F_{\ge \mathbf a}:= \{f\in \mathbb K[S_Q]\mid \delta_\Psi(f)\ge \mathbf{a}\}\quad\mathcal F_{> \mathbf a}:= \{f\in \mathbb K[S_Q]\mid \delta_\Psi(f)> \mathbf{a}\}.$$

We denote  the associated graded algebra by
$$\mathrm{gr}_{\delta_\Psi}\mathbb K[S_Q]:=\bigoplus_{\mathbf a\in\mathbb{Q}^N}\mathcal F_{\ge\mathbf a}/\mathcal F_{>\mathbf a}.$$
By Proposition~\ref{prop:inequality1} (i) we know 
$\delta_\Psi(f_{u})=  \nu_\Psi(f_{u})-\mathcal V_\Psi(f_{u})\le \mathbf 0$,
and hence $\mathcal F_{\ge\mathbf a}/\mathcal F_{>\mathbf a}\not=\{0\}$ implies $\mathbf{a}\le \mathbf 0$. It follows that $\mathcal N:=\bigoplus_{ \mathbf a<\mathbf 0}\mathcal F_{\ge\mathbf a}/\mathcal F_{>\mathbf a}$ is an ideal and $\mathcal F_{\ge\mathbf 0}$ is a subalgebra.

The definition of $\delta_\Psi$ implies that the basis $\{f_u\mid u\in S_Q\}$ of $\mathbb K[S_Q]$ is compatible with the filtration.
Since $\mathcal F_{>\mathbf 0}= \{0\}$, it follows from Proposition \ref{prop:inequality1} that:

\begin{lemma}\label{lemma:basis}
For $\mathbf a\in\mathbb{Q}^N$, the graded component $\mathcal F_{\ge\mathbf a}/\mathcal F_{>\mathbf a}$ has as basis the classes $\overline{f}_u$, $u\in S_Q$, such that $\delta_\Psi(f_{u})=\mathbf a$. In particular: $\mathcal F_{\ge\mathbf 0}= \mathbb K[S^1_Q]$.
\end{lemma}
\begin{remark}
By Lemma~\ref{lemma_finite_generation}, $\mathbb K[S_Q]$ is a finite $\mathbb K[S^1_Q]$-module.
So if $\delta_\Psi$ has the property: $(*)\ \delta(fg)=\delta(g)$ for $f\in  \mathbb K[S^1_Q]$, $g\in  \mathbb K[S_Q]$,
then the finiteness of the image of $\delta_\Psi\vert_{\mathbb K[S_Q]}$ is obvious. But counterexamples
show that $(*)$ does not hold.
\end{remark}
The set $\mathfrak M_Q:=\{\mathbf {a}\in\mathbb Q^N\mid \mathcal F_{\ge \mathbf a}/\mathcal F_{>\mathbf a}\not=\{0\}\}$ is a subset of the totally ordered set $\mathbb Q^N$. If it contains infinitely many elements, then it contains either a strictly increasing or strictly decreasing subsequence. 

\begin{lemma}\label{lemma:no:decreasing}
There exists no strictly decreasing subsequence in the set $\mathfrak M_Q$.
\end{lemma}

\begin{proof}
By Lemma~\ref{lemma_finite_generation},  $\mathbb K[S_Q]$ is a finite $\mathbb K[S^1_Q]$-module. It follows that $\mathbb K[S_Q]$ is a Noetherian $\mathbb K[S^1_Q]$-module.
If there exists an infinite strictly decreasing sequence $\mathbf 0>\mathbf a^1>\mathbf a^2>\ldots$ in $\mathfrak M_Q$, then we get an infinite sequence of proper submodules: 
$$\mathcal F_{\ge \mathbf 0}=\mathbb K[S^1_Q]\subsetneq\mathcal F_{\ge \mathbf a^1}\subsetneq \mathcal F_{\ge \mathbf a^2}\subsetneq \mathcal F_{\ge \mathbf a^3}
\subsetneq \ldots \subsetneq \mathcal F_{\ge \mathbf a^r}\subsetneq \ldots \subsetneq \mathbb K[S_Q],$$
contradicting the ascending chain property of Noetherian modules.
\end{proof}

\begin{lemma}\label{lemma:no:increasing}
There exists no strictly increasing subsequence in the set $\mathfrak M_Q$.
\end{lemma}

\begin{proof}
The proof is by contradiction. Suppose $\mathbf a^1,\mathbf a^2,\ldots$ is a strictly increasing sequence in $\mathfrak M_Q$. Fix $u^1,u^2,\ldots\in S_Q$ such that $\delta_\Psi(f_{u^i})=\mathbf a^i$, $i\in\mathbb N$, and choose $\alpha^1,\alpha^2,\ldots \in\mathbb N^r$ with $\alpha^i\in\mathrm{Rep}_{u^i}$ and $\nu_\Psi(f_{u^i}) =\mathfrak{v}_\Psi(\underline x^{\alpha_i})=\Psi\cdot \alpha^i$.

The restriction of $\mathcal V_\Psi$ to $\mathbb K[S_Q]$ is determined by a linear map $\psi_Q:\mathbb Q^n\rightarrow \Q^N$, \emph{i.e.}, we have $\mathcal V_\Psi(f_u)=\psi_Q(u)$ for all $u\in S_Q$ (see Proposition~\ref{proposition:quasi:valuation} and the proof of 
\cite[Theorem 3.21]{CCFL2}).

The quotient map $\rho:\mathbb K[x_{\chi_1},\ldots,x_{\chi_r}]\rightarrow \mathbb K[X_A]$ (see Sections~\ref{subsec:toric-variety} and \ref{sec:quasi:valuation}) induces a $\N$-linear map $\tilde\rho :\N^A\rightarrow S$,
$\alpha\mapsto \sum_{i=1}^r \alpha_i(1,\chi_i)$. We extend this map $\mathbb{Q}$-linearly and compose it with $\psi_Q$ to a linear morphism $\Psi_Q:\mathbb Q^A\rightarrow \mathbb Q^N$. We denote as well by $\Psi_Q$ the corresponding matrix and set $\Phi=\Psi-\Psi_Q$. It follows for all $i\in \mathbb N$:
$$\delta_\Psi(f_{u^i})=\nu_\Psi(f_{u^i}) -\mathcal V_\Psi(f_{u^i})=(\Psi - \Psi_Q)\cdot \alpha^i=\Phi\cdot \alpha^i.$$

Let $\{e_{\chi_1},\ldots,e_{\chi_r}\}$ be the standard basis of $\mathbb Q^A=\mathbb Q^r$. For $\chi\in A$ one has:
$\Psi_Q\cdot e_\chi = \psi_Q(\chi)\ge \mathcal V_\Psi(f_\chi)$ and $\Psi\cdot e_\chi=\mathfrak{v}_\Psi(x_\chi)$ is the column of $\Psi$ associated to $\chi$. 
It follows from Proposition~\ref{prop:inequality1} that $\mathcal{V}_\Psi(f_\chi)\ge\nu_{\Psi}(f_\chi)$. Since $\chi\in A$, $\mathfrak{v}_\Psi(x_\chi)=\nu_{\Psi}(f_\chi)$, hence all the columns of $\Phi$ are $\leq\mathbf{0}$.

An infinite sequence in $\mathbb N$ contains always an infinite subsequence which is not decreasing. Using an inductive procedure, one can show: for the infinite sequence $(\alpha^i)_{i\in \mathbb N}\subseteq \mathbb N^r$ there exists a  subsequence $(\alpha^{i_k})_{k\in \mathbb N}$ such that we have $\alpha^{i_k}\leq_c \alpha^{i_{k+1}}$ for all $k\ge 1$ with respect to the \emph{componentwise partial order on $\mathbb N^r$}, i.e.: $(a_1,\ldots,a_r)\leq_c (b_1,\ldots,b_r)$ if and only if $a_i\leq b_i$ for any $1\leq i\leq r$.

The corresponding subsequence $(\mathbf a^{i_k})_{k\in \mathbb N}$ of the initial sequence $(\mathbf a^i)_{i\in \mathbb N}$ is still a strictly increasing sequence. So with respect to the lexicographic order on $\mathbb Q^N$ we have:
$$\mathbf{0}< \mathbf a^{i_2} - \mathbf a^{i_1} = \delta_\Psi(f_{u^{i_2}}) -\delta_\Psi(f_{u^{i_1}})=\Phi\cdot (\alpha^{i_2}-\alpha^{i_1}).$$
But, by construction, $\alpha^{i_2}-\alpha^{i_1}$ is a vector in $\mathbb N^r$ and the columns of $\Phi=\Psi-\Psi_Q$ are $\le \mathbf 0$, so $\Phi\cdot  (\alpha^{i_2}-\alpha^{i_1})\le\mathbf 0$, which is a contradiction. It follows: there exists no infinite strictly increasing subsequences in the set $\mathfrak M_Q$.
\end{proof}

We get as an immediate consequence of Lemma~\ref{lemma:no:decreasing} and Lemma~\ref{lemma:no:increasing}:

\begin{corollary}\label{corollary:finite:SQ}
The set $\mathfrak M_Q$ is finite.
\end{corollary}

Translated into commutative algebra, this implies for $\mathrm{gr}_{\delta_\Psi}\mathbb K[S_Q]$:

\begin{corollary}
The associated graded algebra $\mathrm{gr}_{\delta_\Psi}\mathbb K[S_Q]$ has a finite grading, the ideal $\mathcal N$ coincides with its nilradical. In particular, $\mathcal N$ is nilpotent and it is a finitely generated $\mathbb K[S^1_Q]$-module.
\end{corollary}

\begin{proof}[Proof of Theorem~\ref{theorem:finiteness}]
By the definition of $\delta_{\Psi}$ it suffices to show that $\{\delta_{\Psi}(f_u)\mid u\in S\}$ is a finite set. The proof is by contradiction. If $\{\delta_{\Psi}(f_u)\mid u\in S\}$ is an infinite set, then there exists a polytope $Q\in\mathcal Q$ such that $\{\delta_{\Psi}(f_u)\mid u\in S_Q\}$ is an infinite set, which in turn implies that $\mathfrak M_Q$ is an infinite set. But this is not possible by Corollary~\ref{corollary:finite:SQ}.  
\end{proof}

%%%%%%%%%%%%%%%%%%%%%%%%%%%%%%%%%%%%%%%
\section{Radicalization and asymptotic considerations}\label{Sec:Radicalization}
%%%%%%%%%%%%%%%%%%%%%%%%%%%%%%%%%%%%%%%

The radicalization of a quasi-valuation with image in $\mathbb{R}\cup\{\infty\}$ has been studied by various authors in \cite{B,Nag,R1,Rees,Sam}, to name but a few. 
Since the lexicographic order and the Euclidean topology are not always compatible, just
adapting the standard limit construction (used in \cite{B}) does not work in the higher rank case. 
We need to develop new tools.

In this section we give a definition of the radicalization using a universal property which works also for higher rank quasi-valuations. 
This \emph{radicalization} is, if it exists, unique and coincides for $N=1$ with the radicalization constructed by Bergman \cite{B},
see Remark~\ref{remark:bergman}.

We also provide a limit construction for the radicalization of $\nu_\Psi$ using the \emph{Kuratowski convergence of sets}.
In this case we take advantage of the special properties of $\nu_\Psi$ and the basis $\{f_u\}_{u\in S}$ of $\mathbb K[X_A]$. 

\subsection{Radicalization}

For a commutative Noetherian ring $R$, let $\mathfrak w_1:R\rightarrow \mathbb R^N\cup\{\infty\}$ and $\mathfrak w_2:R\rightarrow \mathbb R^N\cup\{\infty\}$ 
be two quasi-valuations such that $\mathfrak w_2$ is radical and $\mathfrak{w}_2(f)\ge \mathfrak{w}_1(f)$ for all $f\in R$.

\begin{definition}\label{Def:Homogenization}\rm
We call $\mathfrak w_2$ the \emph{radicalization} of $\mathfrak w_1$ if it satisfies the following universal property: if $\mathfrak w:R\rightarrow \mathbb R^N\cup\{\infty\}$ is a 
radical quasi-valuation such that $\mathfrak w(f)\ge \mathfrak w_1(f)$ for all $f\in R$, then $\mathfrak w(f)\ge \mathfrak w_2(f)\ge \mathfrak w_1(f)$.
\end{definition}
By definition, the radicalization is unique if it exists.
\begin{remark}\label{remark:bergman}
For $N=1$, the radicalization $\mu^*$ of a quasi-valuation $\mu$ with values in $\mathbb R\cup\{\infty\}$
is defined by $\displaystyle\mu^*(f):=\lim_{\ell\rightarrow\infty}\frac{1}{\ell}\mu(f^\ell)$. The limit $\mu^*$ is a well-defined radical \emph{pseudo-valuation} 
(see \cite[Lemma 1]{B}) and $\mu^*(f)\ge \mu(f)$ for all $f\in R\setminus \{0\}$.
\emph{Pseudo-valuation} (or \emph{loose valuation}, see \cite{T}) 
means that $\mu^*$ satisfies the conditions (1)--(3) and the ``\textit{if}'' part of condition (0) in Definition~\ref{defn:quasi:valuation}.

If $\mu^*$ satisfies in addition the ``\textit{only if}'' part of condition (0), then $\mu^*$ is the radicalization in the sense of Definition~\ref{Def:Homogenization}: 
let $\tilde \mu:R\rightarrow \mathbb R\cup\{\infty\}$ be a radical quasi-valuation such that $\tilde \mu(f)\ge \mu(f)$ for all $f\in R\setminus \{0\}$. 
Since $\tilde\mu$ is radical, one has for $f\in R\setminus \{0\}$ and $\ell\ge 1$:
$\tilde\mu(f)=\frac{1}{\ell}\tilde \mu(f^\ell)\ge \frac{1}{\ell}\mu(f^\ell)$, and hence $\displaystyle\tilde\mu(f)\ge \lim_{\ell\rightarrow\infty}\frac{1}{\ell}\mu(f^\ell)=\mu^*(f)$. 
\end{remark}

For a matrix $\Psi\in M_{N,r}(\mathbb Q)$ let $\mathcal V_\Psi$ and $\nu_\Psi$ be the associated  quasi-valuations  defined on $\mathbb K[X_A]$.
\begin{proposition}\label{r_proposition_homogenization}
The quasi-valuation $\mathcal V_\Psi$ is the radicalization of $\nu_\Psi$.
\end{proposition}

\begin{proof}
We know $\mathcal V_\Psi$ is radical and, by Proposition~\ref{prop:inequality1}, we know $\mathcal V_\Psi(f)\ge  \nu_\Psi(f)$ for all $f\in \mathbb K[X_A]$.

Let $\tilde{\mathcal V}$ be a radical quasi-valuation on $\mathbb K[X_A]$ such that $\tilde{\mathcal V}(f)\ge  \nu_\Psi(f)$ for all $f\in \mathbb K[X_A]\setminus\{0\}$. Given a non-zero function $f=\sum_{u\in S} a_uf_u\in  \mathbb K[X_A]$, we have
$$
\tilde{\mathcal V}(f)\ge\min\{\tilde{\mathcal V}(f_u)\mid a_u\not=0\}
\quad\textrm{and}\quad  {\mathcal V}_\Psi(f)=\min\{{\mathcal V}_\Psi(f_u)\mid a_u\not=0\}.
$$
To prove $\tilde{\mathcal V}_\Psi(f)\ge {\mathcal V}_\Psi(f)$, it suffices to show 
$\tilde{\mathcal V}(f_u)\ge {\mathcal V}_\Psi(f_u)$ for all $u\in S$. This follows immediately by the property of being radical. Indeed, let $\ell\in\mathbb N$ be such that for all $u\in S$ we have: $\ell u\in S_Q^1$ for some polytope $Q$ (Lemma~\ref{lemma:stretch:gives:S101}). It follows by Proposition~\ref{prop:inequality1} that for all $u\in S$:
$$\tilde{\mathcal V}(f_u)=\frac{1}{\ell} \tilde{\mathcal V}(f_{\ell u})\ge \frac{1}{\ell}  \nu_\Psi(f_{\ell u})=\frac{1}{\ell}  \mathcal V_\Psi(f_{\ell u})= \mathcal V_\Psi(f_{u}),$$
which finishes the proof.
\end{proof}
\subsection{Limit considerations}
To define the radicalization of a quasi-valuation $\nu$ via a limit procedure  as in the case $N=1$, 
as a first approach one looks for accumulation points of the sequence  $(\frac{1}{\ell}\nu_\Psi(f^\ell))_{\ell\in\mathbb N}$. The 
example below shows that such a sequence may have multiple accumulation points:
\begin{example}\label{example:multiple:accumulation:points1}
Let $n=2$, $N=2$, $P=[-2,4]\subseteq\R$ and $A=\{-2,-1,0,2,4\}$. Consider the polytopal subdivision $\mathcal Q$ having two 
polytopes $Q_1=[-2,0]$ and $Q_2=[0,4]$ with $A_{Q_1} = \{-2,0\}$ and $A_{Q_2} = \{0,4\}$. Let
\[
\Psi := \left(\begin{array}{ccccc} 1 & 0 & 2 & 0 & 1 \\ 0 & 1 & 1 & 0 & 1 \end{array}\right).
\]
It is easy to check that $\Psi\in C(\mathcal Q,2)$ and that, writing vectors of $\R^2$ as rows, we have
\[
g_\Psi(c, a) = \left\{
\begin{array}{ll}
    (2c + a/2, c + a/2), & \textrm{if }(c, a)\in K(Q_1);\\[0,5cm]
    (2c - a/4, c). & \textrm{if }(c, a)\in K(Q_2).
\end{array}
\right.
\]
Moreover, let $u = (1, -1)$ and $v = (1, 2)$ and $f = f_u + f_v$. One can show that
\[
\frac{1}{\ell}\nu_\Psi(f^\ell) = \left\{
\begin{array}{ll}
(3/2, 1) - \displaystyle\frac{1}{\ell}(3, 1), & \textrm{if }\ell\textrm{ is even};\\[0,5cm]
(3/2, 1/2) + \displaystyle\frac{1}{\ell}(-3/2, 1/2), & \textrm{if }\ell\textrm{ is odd.}
\end{array}
\right.
\]
Hence the sequence has \emph{two} accumulation points $(3/2, 1)$ and $(3/2, 1/2)$. 
Note that these are $\mathcal V_\Psi(f_v)$ and $\mathcal V_\Psi(f_u)$, respectively.
\end{example}

But the real problem is: the Euclidean topology and the lexicographic order, 
they do not harmonize with each other. Even small changes of the terms in the sequence  can lead to 
dramatic changes of the limit respectively the limit inferior of the sequence.
So one needs a new concept.

Let $f\in \mathbb K[X_A]$ be a nonzero function.
By Proposition~\ref{proposition:nu:Psi:max:monomial}, 
$\frac{1}{\ell}\nu_\Psi(f^\ell)$, $\ell\in\mathbb N$, is
the minimum (with respect to the lexicographic order)
of the finite set:
\begin{equation}\label{eq:kuratowski:set:for:f}
M(f)_{\ell}=\left\{\frac{1}{\ell}\nu_\Psi(f_w)\left\vert f^\ell=\sum_{w\in S} a_w f_w, a_w\not=0\right.\right\}\subseteq \mathbb R^N,
\end{equation}
i.e. $\frac{1}{\ell}\nu_\Psi(f^\ell)=\min M(f)_{\ell}$. 
So one attaches to the function $f$ in addition 
the sequence $(M(f)_\ell)_{\ell\in \mathbb N}$ of subsets of $\mathbb R^N$.

%%%%%%%%%%%%%%%%%%%%%%%%%%%%%%%%%%%%%%
%%%%%%%%%%%%%%%%%%%%%%%%%%%%%%%%%%%%%%

\begin{definition}\label{definition:Kuratowski:set:limit}
Let $(M_i)_{i\ge 1}$ be a sequence of subsets of $\mathbb R^N$. The \emph{Kuratowski limit superior} 
of the sequence of sets is:
 $$
 M_{\infty}=\lim_{i\rightarrow\infty} M_i:=\{\mathbf x\in\mathbb R^N\mid \forall\,\epsilon>0:  M_i\cap B_{\epsilon}(\mathbf x)\not=\emptyset \text{\rm\ for infinitely many\ }i\in\mathbb N\}.
 $$
 An element $\mathbf x\in M_\infty$ is called an \emph{accumulation point} (or \emph{cluster point}) of the sequence.
\end{definition}
\begin{remark}
The set $M_\infty$ is closed (and possibly empty) in the Euclidean topology.
\end{remark}
\begin{remark}
The name \emph{Kuratowski limit superior} is a bit confusing in connection with the attempt to define a limit.
There exists also a \emph{Kuratowski limit inferior}, but this notion is not applicable to our case: 
one has to replace in the definition above the phrase \emph{for infinitely many\ $i\in\mathbb N$} by  \emph{for all $i\gg 0$}.
\end{remark}
%%%%%%%%%%%%%
%%%%%%%%%%%%%
%%%%%%%%%%%%%
%%%%%%%%%%%%%
%%%%%%%%%%%%%
For a nonzero function $f\in\mathbb K[X_A]$ let $(M(f)_\ell)_{\ell\in\mathbb N}$
be the sequence of sets defined in \eqref{eq:kuratowski:set:for:f}, and let $M(f)_\infty$
be the Kuratowski limit superior of this sequence of sets.
\begin{definition}\label{definition:kuratowski:limit:radicalization}
The \emph{Kuratowski limit} 
of the sequence $\ell\mapsto\frac{1}{\ell}\nu_\Psi(f^\ell)$ 
is defined to be the \emph{minimal accumulation point in $M(f)_{\infty}$}, i.e:
$$
\Klim_{\ell\rightarrow\infty} \frac{1}{\ell}\nu_\Psi(f^\ell):=\min M(f)_{\infty}.
$$
\end{definition} 
To see that the definition makes sense, first an example:
\begin{example}\label{example:equality:limit:standard:Kuratowski}
Let $u\in S$. Since $\mathcal V_\Psi$ is radical we know:
$$
\frac{1}{\ell}\nu_\Psi(f_u^\ell)=\frac{1}{\ell}\nu_\Psi(f_{\ell u})= \mathcal V_{\Psi}(f_u) +\frac{1}{\ell}\delta_\Psi(f_{\ell u})
$$
The Finiteness Theorem (Theorem~\ref{theorem:finiteness}) implies that in this case $\mathcal V_{\Psi}(f_u)$
is the only accumulation point. So in this case the classical limit construction still works and coincides
with the Kuratowski limit:
$$
\lim_{\ell\rightarrow\infty} \frac{1}{\ell}\nu_\Psi(f_u^\ell)=\mathcal V_\Psi(f_u)=\Klim_{\ell\rightarrow\infty} \frac{1}{\ell}\nu_\Psi(f^\ell).
$$
\end{example}

For a nonzero function $f=\sum_{u\in S} a_u f_u \in \mathbb K[X_A]$ let  $\Delta_f\subseteq\R^n$ be the polytope given by the convex hull of the points 
$\{u\in S\mid a_u\not=0\}$ (note that $\Delta_f\subseteq K(P)$), and set $\Gamma_f=g_\Psi(\Delta_f)\subseteq \mathbb R^N$.

\begin{lemma}\label{lemma:Kuratowski:not:empty1}
If $f\not=0$, then the set of accumulation points $M_{\infty}(f)$  
 is not empty. The set  $M_{\infty}(f)$ is contained in $\Gamma_f$, and 
$\mathbf x\ge \mathcal V_\Psi(f)$ for all $\mathbf x\in  M_{\infty}(f)$.
\end{lemma}

\begin{proof}
Using the difference function $\delta_\Psi$, there is another way of describing the sets $M(f)_{\ell}$, $\ell\ge 1$:
$$
M(f)_{\ell}=\left\{\frac{1}{\ell} \mathcal V_\Psi(f_w)+\frac{1}{\ell}\delta_\Psi(f_w)\left\vert f^\ell=\sum_{w\in S} a_w f_w, a_w\not=0\right.\right\}.
$$
Write $f=\lambda_1 f_{u_1}+\ldots+\lambda_m f_{u_m}$, where $\lambda_1,\ldots,\lambda_m\not=0$ and $u_1,\ldots,u_m\in S$
are pairwise different.
If $f_w$ occurs with a non-zero coefficient in the expansion of $f^\ell$ above, then $f_w$ can be written as 
$f_{u_1}^{\ell_1}\cdots f_{u_m}^{\ell_m}$ such that $\ell_1+\ldots+\ell_m=\ell$. 
It follows: $\frac{1}{\ell}{w}=\frac{\ell_1}{\ell} u_1+\ldots+\frac{\ell_m}{\ell} u_m\in\Delta_f$,
and hence:
$$
\frac{1}{\ell} \mathcal V_\Psi(f_w)=\frac{1}{\ell} g_\Psi(w)= g_\Psi(\frac{1}{\ell}w)\in \Gamma_f.
$$
The polytope $\Delta_f$ is compact, and so is $\Gamma_f=g_\Psi(\Delta_f)$. 
The finiteness of the image of $\delta_\Psi$ (Theorem~\ref{theorem:finiteness}) implies two things: first, 
it follows that the union $\bigcup_{\ell} M(f)_\ell$ is bounded
and hence accumulation points exist, \emph{i.e.} $M(f)_{\infty}\not=\emptyset$; 
second, since $\frac{1}{\ell}  \delta_\Psi(f_w)$ tends to zero as $\ell$ tends to infinity, all accumulation points are points in $\Gamma_f$.

It follows from Lemma~\ref{lemma:extremal:value} that $\mathcal{V}_{\Psi}(f)=\min g_{\Psi}(\Delta_f)=\min \Gamma_f$, hence
$\mathbf x\ge \mathcal V_\Psi(f)$ for all accumulation points $\mathbf x\in  M(f)_{\infty}$.
\end{proof}
\begin{theorem}\label{mathcal:V:is:the:Klimit}
If $f\in\mathbb K[X_A]$ is a nonzero function,  then the Kuratowski limit of the sequence $\ell\mapsto\frac{1}{\ell}\nu_\Psi(f^\ell)$ 
coincides with the value of the radicalization $\mathcal V_{\Psi}$ of $\nu_\Psi$:
$$
\mathcal V_{\Psi}(f)=\Klim_{\ell\rightarrow\infty} \frac{1}{\ell}\nu_\Psi(f^\ell).
$$
\end{theorem}
\begin{proof}
Set $\mathbf a=\mathcal V_{\Psi}(f)$. Write $f=\lambda_1 f_{u_1}+\ldots+\lambda_m f_{u_m}$, where $\lambda_1,\ldots,\lambda_m\not=0$
and the $u_1,\ldots,u_m\in S$ are pairwise different.
Without loss of generality assume the enumeration is such that there exists $1\le i_1\le i_0$ with the following properties:
$\mathcal V_{\Psi}(f_{u_1})=\ldots=\mathcal V_{\Psi}(f_{u_{i_0}})=\mathbf a$ and  $\mathcal V_{\Psi}(f_{u_j})>\mathbf a$ for $j>i_0$, 
$\deg f_{u_1}=\ldots= \deg f_{u_{i_1}}$ and $\deg f_{u_1}>\deg f_{u_{j}}$ for $i_1<j\le i_0$.

Consider the polytope $P\subseteq \R\oplus M_\mathbb R$ spanned by $u_1,\ldots, u_{i_0}$. The convex hull of $u_1,\ldots, u_{i_1}$ is the face $F$
of the polytope $P$ defined by: the first coordinate is equal to $\deg f_{u_1}$.
We assume (w.l.o.g.) $u_1$ is a vertex of this face $F\subseteq P$.

We use these properties of $u_1$ to show that for all $\ell\ge 1$: the term $f_{\ell u_1}$ shows up in the expansion
$f^\ell=\sum_{w\in S} a_wf_w$ with a nonzero coefficient. As a consequence we have
$$
 \frac{1}{\ell}\nu_\Psi(f_{\ell u_1}) = \frac{1}{\ell}\mathcal V_\Psi(f_{\ell u_1})+\frac{1}{\ell}\delta_\Psi (f_{\ell u_1})=\mathbf a+\frac{1}{\ell} \delta_\Psi (f_{\ell u_1})\in M(f)_{\ell}
$$
for all $\ell\ge 1$, which implies: $\mathbf a\in M_{\infty}(f)$.
By Lemma~\ref{lemma:Kuratowski:not:empty1} this implies:
$$
\Klim_{\ell\rightarrow\infty} \frac{1}{\ell}\nu_\Psi(f)=\min M(f)_{\infty}=\mathbf a =\mathcal V_{\Psi}(f),
$$
which proves the proposition.

It remains to prove the claim:  the term $f_{\ell u_1}$ shows up in the expansion
$f^\ell=\sum_{w\in S} \lambda_wf_w$ with a nonzero coefficient. 
As a first step in the proof expand the power: 
\begin{equation}\label{eq:expansion:of:f:ell}
f^\ell=(\lambda_1 f_{u_1}+\ldots+\lambda_m f_{u_m})^\ell=\sum_{\ell_1+\ldots+\ell_m=\ell} \binom{\ell}{\ell_1,\ldots,\ell_m}\lambda_{1}^{\ell_1}\cdots \lambda_{m}^{\ell_m}f_{u_1}^{\ell_1}\cdots f_{u_m}^{\ell_m}.
\end{equation}
The term  $f_{u_1}^\ell=f_{\ell u_1}$ shows up with a nonzero coefficient in the expansion. But there might be other monomials such that 
$f_{u_1}^{\ell_1}\cdots f_{u_m}^{\ell_m}=f_{\ell u_1}$, which could lead to cancellations. The equality
$f_{u_1}^{\ell_1}\cdots f_{u_m}^{\ell_m}=f_{\ell u_1}$ implies that both terms have the same value with respect to $\mathcal V_\Psi$, the same
degree and the same $T$-weight.

If $f_{u_1}^{\ell_1}\cdots f_{u_m}^{\ell_m}$, $\ell_1+\ldots+\ell_m=\ell$, is a monomial showing up in \eqref{eq:expansion:of:f:ell}, then
$$
\mathcal V_{\Psi}(f_{u_1}^{\ell_1}\cdots f_{u_m}^{\ell_m})\ge \sum_{i=1}^m \ell_i\mathcal V_{\Psi}(f_{u_i})\ge \ell \mathbf a.
$$
Note that equality is only possible if $\ell_j=0$ for $j>i_0$. 

Next consider a monomial of the form $f_{u_1}^{\ell_1}\cdots f_{u_{i_0}}^{\ell_{i_0}}$, $\ell_1+\ldots+\ell_{i_0}=\ell$.
By the choice of the enumeration, the monomial 
has the same degree as $f_{\ell u_1}=f_{u_1}^\ell$ only if $\ell_i=0$ for $i_1<i\le i_0$. 

So a monomial occurring in the expansion \eqref{eq:expansion:of:f:ell}
can be equal to $f_{\ell u_1}$ only if it is of the form
$f_{u_1}^{\ell_1}\cdots f_{u_{i_1}}^{\ell_{i_1}}$, $\ell_1+\ldots+\ell_{i_1}=\ell$. By assumption,
$u_1,\ldots, u_{i_1}$  lie in the face $F$ and
$u_1$ is a vertex of $F$.  
But this implies that the $ T$-weight of any monomial $f_{u_1}^{\ell_1}\cdots f_{u_{i_1}}^{\ell_{i_1}}$ lies in $\ell F$ and is different from the $ T$-weight
of  $f_{u_1}^{\ell}$ unless $\ell_2=\ldots=\ell_{i_1}=0$.

It follows: $f_{u_1}^{\ell_1}\cdots f_{u_m}^{\ell_m}=f_{\ell u_1}$ if and only if $\ell_2=\ldots=\ell_m=0$, which proves the claim
and finishes the proof of the proposition.
\end{proof}
\subsection{The case $N=1$}\label{subsec:comparison:with:N=1}
Let $\Psi\in M_{1,r}(\mathbb Q)$.
Remark~\ref{remark:bergman} and Proposition~\ref{r_proposition_homogenization} imply that 
the radicalization $\nu^*_\Psi$ of $\nu_\Psi$ is equal to $\mathcal V_\Psi$.
One can also prove this using the limit construction: recall that $\displaystyle\nu^*_\Psi(f):=\lim_{\ell\rightarrow\infty}\frac{1}{\ell}\nu_\Psi(f^\ell)$.
Example~\ref{example:equality:limit:standard:Kuratowski} shows: $\nu_\Psi^*(f_u)=\mathcal V_{\Psi}(f_u)$ for all $u\in S$. If $f=a_1f_{u_1}+\ldots+a_pf_{u_p}\in \mathbb K[X_A]\setminus\{0\}$ with
$a_1,\ldots,a_p\not=0$ and $u_1,\ldots,u_p\in S$ pairwise distinct, then the minimum property, Lemma~\ref{lemma:extremal:value} and Proposition~\ref{prop:inequality1} imply:
$$
\begin{array}{rcl}
\nu_\Psi^*(f)\ge \min\{\nu_\Psi^*(f_{u_i})\mid 1\le i\le p\}&=& \min\{\mathcal V_\Psi(f_{u_i})\mid 1\le i\le p\}\\
&=&\mathcal V_\Psi(f)\\
&=&\frac{1}{\ell}\mathcal V_\Psi(f^\ell)\\
&\ge&\frac{1}{\ell} \nu_\Psi(f^\ell).
\end{array}
$$
Since $N=1$, the ``sandwich inequalities'': $\nu_\Psi^*(f)\ge\mathcal V_\Psi(f) \ge  \frac{1}{\ell} \nu_\Psi(f^\ell)$ hold for all $\ell\ge 1$. This implies: $\nu_\Psi^*(f)=\mathcal V_\Psi(f)$ for all nonzero $f\in  \mathbb K[X_A]$.

%%%%%%%%%%%%%%%%%%%%%%%%%%
\section{Full rank quasi-valuations and regular triangulations}\label{regular:div:sub:and:fans}
%%%%%%%%%%%%%%%%%%%%%%%%%%

A particular interesting property for quasi-valuations is to be of full rank:
\begin{definition}
Let $X\hookrightarrow \mathbb P(V)$ be an embedded projective variety, denote by $R$ its homogeneous coordinate ring. A quasi-valuation $\nu:R \rightarrow\mathbb Q^N\cup\{\infty\}$
is said to be of \emph{full rank} if the leaves of the associated filtration have dimension at most one.
\end{definition}

\begin{proposition}\label{prop:generic:full:rank}
 Let $X_A\subseteq \mathbb P(\mathbb K^A)$ be the embedded toric variety.
 If $N\ge r$, then there exists an open and dense subset  (in the Euclidean topology) $U\subseteq M_{N,r}(\mathbb R)$
such that $\Psi\in U$ implies $\Psi$ is an element in $C(\mathcal T,N)$ for a regular triangulation, 
and $\mathcal V_\Psi$, $\nu_\Psi$ 
are full rank quasi-valuations.
\end{proposition}

\begin{proof}
There exists an open and dense (in the Euclidean topology) subset $U_1\subseteq M_{N,r}(\mathbb R)$ 
such that the associated regular subdivision is a triangulation.  More precisely, $U_1$ contains the 
complement of a finite union of lower dimensional subspaces  in  $M_{N,r}(\mathbb R)$ (see \cite[Remark 3.36]{CCFL2}).
Denote by $U_2\subseteq M_{N,r}(\mathbb R)$ the subset of matrices of maximal rank $r$, and set 
$U=U_1\cap U_2\subseteq M_{N,r}(\mathbb R)$. The intersection is obviously open, and it is dense in 
$M_{N,r}(\mathbb R)$ in the Euclidean topology: if necessary, for every $\epsilon>0$ 
one can disturb the matrix $\Phi$ to get a new matrix $\Phi_\epsilon$ which is not in the finite union of 
lower dimensional subspaces, which has maximal rank and lies in a ball of radius $\epsilon$ around $\Phi$.

Propositions~\ref{proposition:nu:Psi:max:monomial} and~\ref{proposition:quasi:valuation} imply:
the associated graded algebras have as basis the classes $\{\bar f_u\mid u\in S\}$. So to prove the
proposition, it suffices to show that  $\mathcal V_\Psi$ respectively $\nu_\Psi$ is injective on the basis
$\{f_u\mid u\in S\}\subseteq \mathbb K[X_A]$.

The linear independence of the columns of $\Psi$ implies that the valuation 
$\mathfrak{v}_\Psi$ defined on the polynomial ring $\mathbb K[x_{\chi_1},\ldots,x_{\chi_r}]$
is injective on the monomials. So Proposition~\ref{proposition:nu:Psi:max:monomial} implies:
$\nu_\Psi$ is injective on the basis $\{f_u\mid u\in S\}$. 

Now Proposition~\ref{prop:inequality1} implies the same for $\mathcal V_\Psi$: if
$\mathcal V_\Psi(f_u)=\mathcal V_\Psi(f_w)$, then let $\ell\ge 1$ be such that $\ell u\in S_Q^1$ and $\ell w\in S_{Q'}^1$
for some simplexes $Q,Q'\in\mathcal T$. Since $\mathcal V_\Psi$ is radical it follows immediately:
$\mathcal V_\Psi(f^\ell_u)=\ell\mathcal V_\Psi(f_u)=\ell \mathcal V_\Psi(f_w)=\mathcal V_\Psi(f^\ell_w)$. But this implies
$\nu_\Psi(f^\ell_u)=\mathcal V_\Psi(f^\ell_u)=\mathcal V_\Psi(f^\ell_w)=\nu_\Psi(f^\ell_w)$ and thus $\ell u=\ell w$, which finishes the proof.
\end{proof}

%%%%%%%%%%%%%%%%%%%%%%
%%%%%%%%%%%%%%%%%%%%%%%%%%%%%%%
%%%%%%%%%%%%%%%%%%%%%%%%%%%%%%%
\section{Semi-toric degenerations induced by $\nu_\Psi$}\label{two:graded:algebras}
%%%%%%%%%%%%%%%%%%%%%%%%%%%%%%%
%%%%%%%%%%%%%%%%%%%%%%%%%%%%%%%

Recall that: $X_A\subseteq \mathbb P(\mathbb K^A)$ is the embedded toric variety and $I_A\subseteq \mathbb K[x_{\chi_1},
\ldots,x_{\chi_r}]$ denotes the defining ideal of $X_A$. 
We consider first the case $N=1$. In \cite[Chapter 8]{Stu}, Sturmfels proves:
if a regular triangulation of the polytope $P$ is induced by a generic weight vector $w\in\mathbb R^r$, then the radical of the initial ideal 
$\text{in}_w(I_A)$ coincides with the Stanley-Reisner ideal of the triangulation. This statement was generalized by 
Zhu \cite{Zhu} to the case of an arbitrary regular polytopal subdivision.

In this section, we prove a similar result for all 
regular polytopal subdivisions using the higher rank quasi-valuations $\nu_\Psi$.

\subsection{Nilpotent elements} Given $\Psi\in M_{N,r}(\mathbb Q)$, let $\mathcal Q$ be the polytopal subdivision such that $\Psi\in C(\mathcal Q,N)$, and let 
$\mathrm{gr}_{\nu_\Psi} \mathbb K[X_A]$ be the associated graded algebra. By Proposition~\ref{proposition:nu:Psi:max:monomial}, 
the classes $\{\bar f_u\mid u\in S\}$ form a vector space basis for $\mathrm{gr}_{\nu_\Psi} \mathbb K[X_A]$. 
The goal of this section is to describe $\mathrm{Red}(\mathrm{gr}_{\nu_\Psi}\mathbb K[X_A])$, the reduced algebra 
associated to $\mathrm{gr}_{\nu_\Psi}\mathbb K[X_A]$.

\begin{lemma}\label{lemma:nilpotent}
If $u\in S$ but $u\not\in S^1_Q$ for all $Q\in\mathcal Q$, then $\bar f_u$ is nilpotent in $\mathrm{gr}_{\nu_\Psi}\mathbb K[X_A]$.
\end{lemma}

\begin{proof}
If $u\in S$ but $u\not\in S^1_Q$ for all $Q\in\mathcal Q$, then Proposition~\ref{prop:inequality1} implies $\mathcal V_{\Psi}(f_u)>\nu_\Psi(f_u)$. Let $\ell>0$ be such that $\ell u\in S^1_Q$ for some $Q\in \mathcal Q$ (Lemma~\ref{lemma:stretch:gives:S101}). It follows: 
$$\nu_\Psi(f^\ell_u)=\mathcal{V}_{\Psi}(f_u^\ell)=\ell \mathcal V_{\Psi}(f_{u})>\ell\nu_\Psi(f_u),$$ 
which implies $\bar f^\ell_u=0$.
\end{proof}

We describe the multiplication only for elements of the following form: 

\begin{lemma}
Let $u\in S^1_{Q'}$ and $w\in S^1_{Q''}$ for some polytopes $Q',Q''$  in $\mathcal Q$.
\begin{enumerate}
\item[\rm (i)] $\bar f_{u}\bar f_{w}=\bar f_{u+w}$ in $\mathrm{gr}_{\nu_\Psi}\mathbb K[X_A]$ if there exists a polytope $Q$ such that $u,w\in S^1_Q$.
\item[\rm (ii)] If such a polytope in (i) does not exist, then $\bar f_{u}\bar f_{w}$ is nilpotent in $\mathrm{gr}_{\nu_\Psi}\mathbb K[X_A]$. 
\end{enumerate}
\end{lemma}

\begin{proof}
The first claim is evident, so suppose there is no $\tilde Q\in\mathcal Q$ such that $u,w\in S^1_{\tilde Q}$. If there exists no polytope $Q\in\mathcal Q$ sucht that $u+w \in  S^1_{Q}$, then Lemma~\ref{lemma:nilpotent} implies the claim. If $u+w\in  S^1_{Q}$ for some polytope $Q\in\mathcal Q$, then either $Q\not=Q''$ or $Q\not=Q'$ (or not equal to both), so we get a strict inequality: 
$$\nu_\Psi(f_{u+w})=\mathcal V_\Psi(f_{u+w})>\mathcal V_\Psi(f_{u})+\mathcal V_\Psi(f_{w})=\nu_\Psi(f_{u})+\nu_\Psi(f_{w}),$$
which implies that the product $\bar f_{u}\bar f_{w}$ is nilpotent in $\mathrm{gr}_{\nu_\Psi}\mathbb K[X_A]$. 
\end{proof}

So if we replace $\mathrm{gr}_{\nu_\Psi}\mathbb K[X_A]$ by its reduced algebra
$\mathrm{Red}(\mathrm{gr}_{\nu_\Psi}\mathbb K[X_A])$, then, using the multiplication rules described above, the same proof as for \cite[Theorem 5.1]{CCFL2} shows:

\begin{theorem}\label{coro:geometric2}
The reduced algebra $\mathrm{Red}(\mathrm{gr}_{\nu_\Psi}\mathbb K[X_A])$ is finitely generated. The variety $Z_0:=\mathrm{Proj}(\mathrm{Red}(\mathrm{gr}_{\nu_\Psi}\mathbb K[X_A]))$ is reduced, it is the irredundant union of the toric varieties $Z_{Q} := \mathrm{Proj}(\mathbb K[S^1_Q])$, where $Q$ runs over the set of all polytopes  in $\mathcal Q$. The variety $Z_0$ is equidimensional of dimension $\dim X_A$. In particular, it depends only on $\mathcal Q$ and not on the choice of $\Psi\in C(\mathcal Q,N)\cap M_{N,r}(\mathbb{Q})$.
\end{theorem}

\begin{corollary}\label{Cor:TriangulationSR}
Let $\Psi\in C(\mathcal{Q},N)$. The reduced algebra $\mathrm{Red}(\mathrm{gr}_{\nu_\Psi}\mathbb K[X_A])$ is isomorphic to the Stanley-Reisner algebra associated to $\mathcal Q$.
\end{corollary}
\subsection{Comparison of the degenerations}
For $\Psi\in M_{N,r}(\mathbb{Q})$ let $\mathcal{Q}=(Q_i,A_i)_{i\in I}$ be the polytopal subdivision $\mathcal{Q}$ such that $\Psi\in C(\mathcal{Q},N)$. 
The subdivision of $P$ induces a subdivision of $K(P)$ into the cones $K(Q_i)$, $i\in I$. One has an induced decomposition of $S$ into the union
of the $S_{Q_i}=S\cap K(Q_i)$, $i\in I$, and the corresponding subalgebras $\mathbb K[S_{Q_i}]\subseteq \mathbb K[S]=\mathbb K[X_A]$.
It has been shown in \cite[Theorem 5.1]{CCFL2} that the flat degeneration of $\mathbb K[X_A]$ associated to $\mathcal V_\Psi$ breaks up
$\mathbb K[X_A]$ into the union of the algebras $\mathbb K[S_{Q_i}]$, $i\in I$:
\par  
\emph{$\mathrm{Proj} (\mathrm{gr}_{\mathcal V_\Psi}\mathbb K[ X_A])$ is an equidimensional projective (not necessarily irreducible) variety, 
it is the irredundant union of the toric  varieties $X_Q=\mathrm{Proj}(\mathbb K[S_Q])$, where $Q$ runs over all polytopes  in $\mathcal Q$.} 
In particular, it depends only on $\mathcal Q$ and not on the choice of  $\Psi\in C(\mathcal Q,N)\cap M_{N,r}(\mathbb{Q})$.

As a consequence we see: {\it

(I) $\mathrm{Proj} (\mathrm{gr}_{\mathcal V_\Psi}\mathbb K[X_A])$ as well as 
$\mathrm{Proj}(\mathrm{Red}(\mathrm{gr}_{\nu_\Psi}\mathbb K[X_A]))$ depend only on 
$\mathcal Q$ and not on the choice of  $\Psi\in C(\mathcal Q,N)\cap M_{N,r}(\mathbb{Q})$.

(II) The inclusions $\mathbb K[S^1_Q]\subseteq \mathbb K[S_Q]$, $Q\in\mathcal Q$, glue together to a finite morphism}
$$
\mathrm{Proj} (\mathrm{gr}_{\mathcal V_\Psi}\mathbb K[X_A])\rightarrow \mathrm{Proj}(\mathrm{Red}(\mathrm{gr}_{\nu_\Psi}\mathbb K[X_A])).
$$
In a subsequent article \cite{CFL5}, the higher rank Gr\"obner fan in $M_{N,r}(\mathbb R)$ for the ideal $I_A$
will be described. 
Theorem~\ref{coro:geometric2} implies that, as in the case $N=1$ (\cite{Stu}), the higher rank Gr\"obner fan
is a refinement of the higher rank GKZ-fan.
%%%%%%%%%%%%%%%%%%%%%%%%
%%%%%%%%%%%%%%%%%%%%%%%%
%%%%%%%%%%%%%%%%%%%%%%%%

\end{document}